\documentclass[oneside, 11pt, reqno, a4paper]{amsart}
\usepackage[utf8]{inputenc}

\usepackage{amsfonts}
\usepackage{amsmath}
\usepackage{amssymb}
\usepackage{amsthm}
\usepackage[a4paper]{geometry}
\usepackage{mathrsfs} 
\usepackage[dvipsnames]{xcolor}
\usepackage[colorlinks=true, linkcolor=blue, citecolor=blue, urlcolor=black]{hyperref}

\usepackage{appendix}
\usepackage{enumerate}
\usepackage{geometry}
\usepackage{tikz-cd} 
\usepackage{orcidlink}

\usepackage[
    backend=biber,
    labeldate=year,
    date=year,
    natbib=true,
    url=false, 
    doi=false,
    eprint=false,
    style=numeric-comp,
    sorting=nyt,
    abbreviate=false,
    isbn=false,
    maxcitenames=9,
    maxbibnames=9,
    doi=true,
    giveninits = true]{biblatex}
\AtEveryBibitem{
  \clearlist{language}
  \clearfield{labelmonth}
  \clearfield{note}
}
\theoremstyle{plain}
\newtheorem{theorem}{Theorem}
\newtheorem{proposition}[theorem]{Proposition}
\newtheorem{lemma}[theorem]{Lemma}

\newtheorem{definition}[theorem]{Definition}

\newtheorem{conjecture}[theorem]{Conjecture}

\theoremstyle{definition}

\numberwithin{theorem}{section}
\numberwithin{equation}{section} 

\newcommand{\set}[1]{\left\{ #1 \right\}}
\newcommand{\norm}[1]{\left \lVert  #1 \right \rVert}
\newcommand{\abs}[1]{\left\lvert #1 \right\rvert}

\newcommand{\vertiii}[1]{{\left\vert\kern-0.25ex\left\vert\kern-0.25ex\left\vert #1 
    \right\vert\kern-0.25ex\right\vert\kern-0.25ex\right\vert}}

\newcommand{\Z}{\mathbb{Z}}

\newcommand{\R}{\mathbb{R}}
\newcommand{\N}{\mathbb{N}}

\newcommand{\calD}{\mathcal{D}}

\newenvironment{assumptionlist}
 {\begin{list}{}{\setlength{\labelwidth}{2.6em}\setlength{\labelsep}{0.6em}%
  \setlength{\leftmargin}{3.2em}\setlength{\itemsep}{0.2em}%
  }}
 {\end{list}}

\title[Continuous symmetry breaking in discrete IPS]{Continuous symmetry breaking in discrete interacting particle systems:  a Mermin--Wagner theorem and massless correlation bounds}
\author{Jonas K\"oppl \, \orcidlink{0000-0001-9188-1883}}
\address{Universität Münster, Germany.}
\email{jonas.koeppl@uni-muenster.de}
\date{\today}
\keywords{Interacting particle systems, stationary measures, time reversal, Goldstone}
\subjclass{Primary 82C22; Secondary 60K35} 
\begin{document}

\begin{abstract} 
    We consider interacting particle systems on $\Z^d$ with finite local state space whose dynamics admits a stationary Gibbs measure for a quasilocal specification. Neither reversibility nor translation invariance is assumed. In this setting, we ask under which conditions the system can maintain sufficient spatial order to move coherently along a time-periodic orbit, thereby breaking the time-translation invariance of the underlying dynamical equation. The main findings are twofold. 
    First, we prove a Mermin--Wagner-type theorem: in dimensions one and two, if the dependence of the rates and of the specification on distant spins decays at least like $\abs{x}^{-2d}$, then every Gibbs measure for the specification is stationary. This excludes time-translation symmetry breaking, such as non-trivial time-periodic orbits, for translation-invariant, non-degenerate dynamics and translation-invariant initial distributions. 
    Second, in dimensions $d\geq3$, we show that if time-periodic behaviour occurs, then the system must exhibit strong spatial order, expressed in terms of an algebraic lower bound of the order $\abs{x}^{2-d}$ on point-to-set correlations, as predicted via non-rigorous arguments in the physics literature. Our arguments in particular apply to the examples of time-periodic orbits constructed by Jahnel and Külske in \cite{jahnel_class_2014}. 
\end{abstract}
\maketitle
\section{Introduction}
We consider interacting particle systems on the $d$-dimensional integer lattice $\Z^d$, which are Markov processes on the state space $\Omega := \{1,\dots,q\}^{\Z^d}$ specified in terms of generators of the form 
\begin{equation}
    \mathscr{L}f(\eta)
    :=
    \sum_{x\in\Z^d}\sum_{\xi_x=1}^q c_x(\eta, \xi_x)[f(\xi_x\eta)-f(\eta)], \quad \eta \in \Omega,
\end{equation}
for local observables $f:\Omega\to\R$. The transition rates $c_x(\eta,\xi_x)$ can be interpreted as the infinitesimal rate at which the particle at site $x$ switches from state $\eta_x$ to $\xi_x$, given that the rest of the system is currently in state $\eta_{x^c}$. We will denote the semigroup generated by $\mathscr{L}$ by $(S_t)_{t\geq0}$ and the set of probability measures on $\Omega$ by $\mathcal{M}_1(\Omega)$. \medskip 

In this article, we are primarily interested in the symmetries of the transition rates and in which sense these symmetries can be broken. As an example, consider the Glauber dynamics for the Ising model. Then the transition rates are clearly invariant under global spin flip, however, in $d\geq2$ at sufficiently low temperatures there exist time-stationary measures for the dynamics which are not invariant under global spin flips. So this symmetry can be spontaneously broken in infinite volume systems. However, this is a discrete symmetry and not the type of symmetry we consider in this article. An obvious and hence often overlooked continuous symmetry of interacting particle systems is that the transition rates do not depend on time and are thus invariant under time translations. Since for every time-stationary measure $\nu$ the sequence $(\nu S_t)_{t\geq0}$ is also invariant under time-shifts, one has to be a bit careful when defining the notion of time-translation symmetry breaking. 
\medskip 

\noindent 
We will say that \textit{(spontaneous) time-translation symmetry breaking}  occurs if 
\begin{enumerate}[\bfseries (TTSB)]
    \item $\exists \mu \in \mathcal{M}_1(\Omega)$, $\exists \tau >0$, and a local observable $f:\Omega \to \R$ such that 
    \begin{equation*}
        \limsup_{t\to\infty}\abs{\mu S_t[f] - \mu S_{t+\tau}[f]} >0. 
    \end{equation*}
\end{enumerate}
Equivalently, this can be formulated as the strict inclusion 
\begin{equation*}
    \begin{split}
    \mathscr{S} := &\{\mu \in \mathcal{M}_1(\Omega)\colon \mu \text{ is stationary for $(S_t)_{t\geq0}$}\} 
    \\
    \subsetneq &\{\mu \in \mathcal{M}_1(\Omega)\colon \exists \mu_0 \in \mathcal{M}_1(\Omega) \ \exists t_n \uparrow \infty \text{ s.t. } \mu = \lim_{n \to \infty} \mu_0 S_{t_n}\} =: \mathscr{A}.
     \end{split}
\end{equation*}
We will call the set $\mathscr{A}$ the \textit{attractor}. It contains all possible limit points of the dynamics. The possibly easiest to imagine way in which this inclusion happens to be strict is that there is a time-periodic orbit, i.e., 
\begin{equation*}
    \exists \mu \in \mathcal{M}_1(\Omega) \ \exists \tau >0 \text{ such that } \mu = \mu S_\tau  \text{ but }  \mu S_t \neq \mu \text{ for all } t\in (0,\tau). 
\end{equation*}
Through the lens of symmetry breaking, this can be interpreted as a reduction of the usual continuous shift symmetry by any $t>0$ to a discrete symmetry under shifts $t\in \tau\mathbb{N}$. 
\medskip 

First note, that for interacting particle systems in finite volumes the ergodic theorem for continuous time Markov chains rules out the existence of non-stationary limit points for the dynamics and thus time-translation symmetry breaking has to be a collective effect of infinitely many interacting components. It requires the states of the particles to move coherently despite the noise and the asynchronous updates, and the question we investigate is:
\begin{equation*}
    \textit{How much spatial order is required for such a coherent motion in time?}
\end{equation*}
This question has previously been considered in the physics literature, where non-rigorous arguments \cite{bennett_stability_1990,grinstein_temporally_1993} and numerical studies of specific models \cite{avni_nonreciprocal_2025,avni_dynamical_2025} suggest that systems with short-range interactions can exhibit time-translation symmetry breaking in dimensions $d\geq3$, but not in dimensions one and two. Moreover, in \cite{chate-grinstein96,maes_rotating_2011} it is suggested that for measures on time-periodic orbits (or more generally for elements of $\mathscr{A}\setminus \mathscr{S}$), the spatial correlations should exhibit massless decay.
Mathematically, much less is known. In dimension one,  systems with finite-range or exponentially decaying dependencies cannot exhibit time-periodic behaviour, see \cite{mountford_coupling_1995,ramirez_relative_1996,jahnel_restriction_2026}, whereas the examples constructed in \cite{jahnel_class_2014, jahnel_time-periodic_2024} show that the situation is different in $d\geq3$ and for systems with long-range interactions in $d=1,2$. In two dimensions, the picture is less complete and time-periodic behaviour has only been ruled out under some additional assumptions \cite{jahnel_long-time_2025,koppl_absence_2026}. 
\medskip 

The main contributions of this article are two-fold. Under the additional regularity assumption that the interacting particle system admits a quasilocal stationary measure $\mu$ we prove 
\begin{enumerate}[(i)]
    \item \textit{a Mermin--Wagner-type theorem}: In dimensions one and two, if both the transition rates and the specification $\gamma$ of the quasilocal measure $\mu$ have short-range interactions, then every Gibbs measure for $\gamma$ is stationary for the dynamics. Combined with the results from \cite{jahnel_dynamical_2023}, this rules out time-translation symmetry breaking for translation-invariant initial distributions. We will see that the analogy to the classical Mermin--Wagner theorem is not just via the absence of continuous symmetry breaking in $d=1,2$ but also via the proof technique. 
    \item \textit{massless lower bounds}: In dimensions $d\geq3$, if both the transition rates and the specification $\gamma$ are short-range, then every Gibbs measure for $\gamma$ that is not stationary for the dynamics must exhibit slow, algebraic decay of correlations. More precisely, for suitable local observables, the information that spins outside of a box of radius $R$ carry beyond the tail decays no faster than $R^{2-d}$. This in particular applies to the measures on the time-periodic orbits constructed in \cite{jahnel_class_2014} and gives a rigorous counterpart to the massless correlation decay predicted in \cite{chate-grinstein96}.  
\end{enumerate}
Note that the additional assumption of admitting a quasilocal stationary measure (as well as all other technical assumptions made in the following sections) is satisfied by the examples constructed in \cite{jahnel_class_2014,jahnel_time-periodic_2024}, but the author would nevertheless like to get rid of it in future work, since it does not seem to be justified in general, at least for discrete time versions of interacting particle systems, see \cite{toom_fernandez_03}, although their example does not seem to work for asynchronous updates in continuous time. 

\subsection*{Organisation of the manuscript}We begin by making the setting and notation precise in Section~\ref{section:setting-main-results} and then explain the proof strategy for our main results along the main technical lemmata in Section~\ref{section:proof-strategy}. In Section~\ref{section:extension-outlook}, we comment on possible extensions to more general settings and also provide an outlook on further directions of research that could be considered in the future. The proofs of the technical lemmata are then given in Section~\ref{section:proofs}.

\section{Setting and main results}\label{section:setting-main-results}
Let $d,q\in \N$ and consider the configuration space $\Omega := \Omega_0^{\Z^d}$, where $\Omega_0:=\{1,\dots,q\}$ is the local state space. We will equip $\Omega$ with the product topology and the corresponding Borel $\sigma$-algebra $\mathcal{F}$. For $\Lambda \subset \Z^d$ we write $\Omega_\Lambda := \Omega_0^\Lambda$, let $\mathcal{F}_\Lambda$ be the $\sigma$-algebra generated by the spins in $\Lambda$, and write $\Lambda \Subset \Z^d$ if $\Lambda$ is finite. A function $f:\Omega \to \R$ is called local if it is $\mathcal{F}_\Lambda$-measurable for some $\Lambda \Subset \Z^d$. 
For $\eta \in \Omega$, the restriction of $\eta$ to $\Lambda$ is denoted by $\eta_\Lambda$, and $\xi_\Lambda\eta_{\Lambda^c}$ is the configuration that agrees with $\xi$ on $\Lambda$ and with $\eta$ on $\Lambda^c$. For the special case $\Lambda=\{x\}$ we also use the shorthand notation $\eta_{x}$ and $\eta_{x^c}$.  When only a single site $x$ is modified we will also write $\eta^{x,j}$ for the configuration that agrees with $\eta$ everywhere except at site $x$ where it is equal to $j$. 
The set of probability measures on $\Omega$ will be denoted by $\mathcal{M}_1(\Omega)$, the space of continuous real-valued functions by $C(\Omega)$, and by $\norm{\cdot}_\infty$ the usual supremum norm on $C(\Omega)$. The $\ell^\infty$-distance between two sites $x,y \in \Z^d$ will be written as $\abs{x-y}_\infty$. The $\ell^\infty$-balls of radius $R$ around the origin will be denoted by $B_R :=\{x\in\Z^d\colon \abs{x}_\infty \leq R\}$. 
We will often use the notation $\mu(f):=\int_\Omega f d\mu$ for the expectation of bounded measurable functions $f:\Omega\to \R$ with respect to $\mu$. For $\eta\in \Omega$ and $\Lambda \Subset \Z^d$ we will also write $\mathbf{1}_{\eta_\Lambda}$ for the indicator function of the cylinder event $[\eta_\Lambda] = \{\omega \in \Omega\colon \omega_\Lambda = \eta_\Lambda\}$ and use the shorthand notation $\mu(\eta_\Lambda) :=\mu(\mathbf{1}_{\eta_\Lambda})$ for the probability of seeing the configuration $\eta_\Lambda$ in $\Lambda$. 
\subsection{Interacting particle systems} We consider continuous-time Markovian dynamics on $\Omega$, namely interacting particle systems, and adopt the notation and exposition of the classical reference \cite[Chapter I]{liggett_interacting_2005}. 
In our setting, the generator $\mathscr{L}$ is given via a collection of single-site transition rates $\eta \mapsto c_x(\eta,\xi_x)\geq0$, $x\in\Z^d, \xi_x \in \{1,\dots,q\}$ which are continuous functions of $\eta$. These rates can be interpreted as the infinitesimal rate at which the particle at site $x$ switches from the state $\eta_x$ to $\xi_x$ given that the rest of the system is currently in the state $\eta_{x^c}$. The full dynamics of the interacting particle system is then given as the superposition of these local dynamics, i.e., 
\begin{equation}\label{def:generator}
    \mathscr{L}f(\eta)
    :=
    \sum_{x\in\Z^d}\sum_{\xi_x \in\Omega_0} c_x(\eta, \xi_x)[f(\xi_x\eta)-f(\eta)], \quad \eta \in \Omega,
\end{equation}
where $f:\Omega\to\R$ is a local function. In \cite[Chapter I]{liggett_interacting_2005} it is shown that the following two conditions are sufficient to guarantee that the dynamics are well-defined. 
\begin{assumptionlist}
    \item[$\mathbf{(L1)}$] The total rate at which the particle at a particular site changes its spin is uniformly bounded, i.e., 
    \begin{equation*}
        \sup_{x\in\Z^d}\sum_{\xi_x \in \Omega_0}\norm{c_x(\cdot, \xi_x)}_\infty < \infty
    \end{equation*}
    \item[$\mathbf{(L2)}$] and the total influence of all other particles on a single particle is uniformly bounded, i.e., 
    \begin{equation*}
        \sup_{x\in \Z^d}\sum_{y\neq x}\sum_{\xi_x\in \Omega_0}\delta_y(c_x(\cdot, \xi_x)) < \infty,
    \end{equation*}
    where 
    \begin{equation*}
        \delta_y(f) := \sup\{\abs{f(\eta)-f(\xi)}\colon \eta_{y^c} = \xi_{y^c}\}
    \end{equation*}
    measures how strongly $f$ depends on the spin at site $y$. 
\end{assumptionlist}
Under these conditions, one can then show that the operator $\mathscr{L}$ defined in \eqref{def:generator} is the generator of a well-defined Markov process with semigroup $(S_t)_{t\geq0}$ and that a core of $\mathscr{L}$ is given by the space of functions with finite total oscillation, i.e.,
\begin{equation*}
    D(\Omega) := \left\{f\in C(\Omega)\colon \sum_{x\in \Z^d}\delta_x f < \infty\right\}. 
\end{equation*}
Throughout this manuscript, we will say that a measure $\mu$ is \textit{(time-)stationary (for the dynamics)} if 
\begin{equation*}
    \forall t\geq0: \quad \mu S_t = \mu. 
\end{equation*}
An equivalent condition for this is that for all local functions $f:\Omega \to \R$ we have $\mu(\mathscr{L}f) = 0$. 

\subsection{Quasilocal measures and their specifications}
By compactness, an interacting particle system satisfying the assumptions $\mathbf{(L1)-(L2)}$ always admits at least one stationary measure $\mu \in \mathcal{M}_1(\Omega)$. For technical reasons, we will make a technical assumption on the existence of a sufficiently regular stationary measure. This regularity is captured in the notion of \textit{quasilocality}, see the textbooks \cite{georgii_gibbs_2011,friedli_statistical_2017,bovier_statistical_2006} for more background. 
\begin{definition}
A \textit{specification} $\gamma =(\gamma_\Lambda)_{\Lambda \Subset \Z^d}$ is a family of probability kernels $\gamma_\Lambda$ from $\Omega_{\Lambda^c}$ to $\mathcal{M}_1(\Omega)$ with the following properties. 
\begin{enumerate}
    \item Each $\gamma_\Lambda$ is \emph{proper}, i.e., if  $\Delta \subset \Lambda^c$, then 
    \begin{equation*}
        \gamma_\Lambda(\eta_\Lambda \eta_\Delta \lvert \eta_{\Lambda^c}) = \gamma_\Lambda(\eta_\Lambda \lvert \eta_{\Lambda^c}) \mathbf{1}_{\eta_\Delta}(\eta_{\Lambda^c}).
    \end{equation*}
    In words, $\gamma_\Lambda(\cdot\lvert \eta_{\Lambda^c})$ is concentrated on the configurations that agree with $\eta$ outside of $\Lambda$. 
    \item The probability kernels are \emph{consistent} in the sense that if $\Delta \subset \Lambda \Subset \Z^d$, then 
    \begin{equation*}
        \gamma_\Lambda(\gamma_\Delta(\eta_\Delta\lvert \cdot)\lvert\eta_{\Lambda^c}) 
        =
        \gamma_\Lambda(\eta_\Delta\lvert \eta_{\Lambda^c}). 
    \end{equation*}
\end{enumerate}
We say that a specification $\gamma$ is \emph{quasilocal} if for every $\Lambda \Subset \Z^d$ and every $\xi_\Lambda \in \Omega_\Lambda$ the function $\eta \mapsto \gamma_\Lambda(\xi_\Lambda \lvert \eta_{\Lambda^c})$ is continuous. 
\end{definition}
Using this terminology, we say that a measure $\mu \in \mathcal{M}_1(\Omega)$ is \emph{quasilocal} if there is a quasilocal specification $\gamma$ such that
\begin{equation}\label{eqn:dlr}
    \int_\Omega \gamma_\Lambda(A \lvert \eta_{\Lambda^c})\ \mu(d\eta) = \mu(A) \quad \text{for all } \Lambda \Subset \Z^d \text{ and } A \in \mathcal{F},
\end{equation}
i.e., if $\gamma_\Lambda(\cdot\lvert \eta_{\Lambda^c})$ is a version of the conditional distribution of $\eta_\Lambda$ under $\mu$ given $\mathcal{F}_{\Lambda^c}$ for every $\Lambda \Subset \Z^d$. In this situation, one also calls the measure $\mu$ a \textit{Gibbs measure for $\gamma$}. We denote the set of Gibbs measures for $\gamma$ by $\mathscr{G}(\gamma)$. The defining equations \eqref{eqn:dlr} are also called DLR equations. 
\subsection{Main results}
Before we can state our main results precisely, let us introduce some stronger conditions on the transition rates and the specification that will turn out to be crucial for our results.

\noindent 
\textbf{Conditions on the rates.}
\begin{assumptionlist}
    \item[$\mathbf{(R1)}$] For every $x \in \Z^d$ and $\xi_x\in\Omega_0$, the function $\eta\mapsto c_x(\eta,\xi_x)$ is continuous. 
    \item[$\mathbf{(R2)}$] The rates are uniformly bounded, i.e., 
    \begin{equation*}
        c_* :=\sup_{x\in\Z^d}\sum_{\xi_x \in \Omega_0}\norm{c_x(\cdot,\xi_x)}_\infty < \infty. 
    \end{equation*}
    \item[$\mathbf{(R3_\alpha)}$] The dependence of the rates on distant spins decays polynomially with exponent $\alpha >0$, i.e., 
    \begin{equation*}
        \exists C>0: \quad \sum_{\xi_x \in \Omega_0}\delta_z c_x(\cdot,\xi_x)
        \leq C(1+\abs{x-z}_\infty)^{-\alpha} \quad \text{for all } z \neq x. 
    \end{equation*}
\end{assumptionlist}
\textbf{Conditions on the specification.}
\begin{assumptionlist}
    \item[$\mathbf{(S1)}$] The specification $\gamma$ is quasilocal. 
    \item[$\mathbf{(S2)}$] The specification $\gamma$ is \textit{non-null}, i.e., for some $\delta>0$
    \begin{equation*}
        \inf\{\gamma_x(\xi_x\lvert \eta_{x^c})\colon x \in \Z^d, \xi_x \in \Omega_0, \eta \in \Omega\} \geq \delta >0.
    \end{equation*}
    \item[$\mathbf{(S3_\alpha)}$] The dependence of the single-site kernels $\gamma_x(\cdot \lvert \cdot)$ on distant spins decays polynomially with exponent $\alpha>0$, i.e., 
    \begin{equation}
        \exists C>0: \quad \sum_{\xi_x \in \Omega_0}\delta_z \gamma_x(\xi_x\lvert \cdot)
        \leq C(1+\abs{x-z}_\infty)^{-\alpha} \quad \text{for all } z \neq x. 
    \end{equation}
\end{assumptionlist}
Throughout the rest of the manuscript $\delta$ will denote the constant from condition $\mathbf{(S2)}$ and $\alpha,C$ the exponent respectively the constant from $\mathbf{(S3_\alpha)}$ and $\mathbf{(R3_\alpha)}$. Note that the conditions on the transition rates in particular imply that the interacting particle system is well-defined when $\alpha > d$. 

\subsubsection{A Mermin--Wagner-type theorem} Our first main result states that, in dimensions one and two, if the interacting particle system admits one stationary Gibbs measure, then all Gibbs measures have to be stationary for the dynamics. The examples constructed in \cite{jahnel_time-periodic_2024,jahnel_class_2014} show that both the assumptions on the dimension and the decay of the rates are sharp. 

\begin{theorem}\label{thm:mermin-wagner-type}
    Let $d\in \{1,2\}$ and assume $\mathbf{(S1)}, \mathbf{(S2)}, \mathbf{(S3_\alpha)}$ and $\mathbf{(R1)},\mathbf{(R2)}, \mathbf{(R3_\alpha)}$ are satisfied for some $\alpha \geq 2d$. If some $\nu \in \mathscr{G}(\gamma)$ is stationary for the dynamics, then every element of $\mathscr{G}(\gamma)$ is stationary for the dynamics. 
\end{theorem}

This extends \cite[Theorem 3.1 and Theorem 3.3]{kunsch_non_1984} and \cite[Proposition 18 and Theorem 11]{jahnel_dynamical_2023} which give a similar conclusion under a very restrictive quantitative mixing assumption that is hard to verify without making additional high-temperature assumptions. 

\subsubsection{Massless lower bounds} In dimensions $d\geq3$, the next main result quantifies the spatial dependence of Gibbs measures that are not stationary under the dynamics. To state it, let $\mathcal{T}:=\cap_{n \in \N}\mathcal{F}_{B_n^c}$ be the tail $\sigma$-algebra. Then for any local function $f:\Omega \to \R$ and $\mu\in \mathcal{M}_1(\Omega)$ the quantity 
\begin{equation*}
    \text{Var}_\mu\left(\mathbb{E}_\mu[f\lvert \mathcal{F}_{B_R^c}]-\mathbb{E}_\mu[f\lvert \mathcal{T}]\right) 
\end{equation*}
measures how much the spins outside of $B_R$ contribute to the prediction of $f$ beyond the information that is already contained in the tail. By a martingale argument it is easy to see that this variance decays to $0$ as $R$ tends to infinity. For non-stationary Gibbs measures we provide a lower bound of the order $R^{2-d}$ for the speed of convergence. 

\begin{theorem}\label{thm:massless}
    Let $d\geq 3$ and assume $\mathbf{(S1)}, \mathbf{(S2)}, \mathbf{(S3_\alpha)}$ and $\mathbf{(R1)},\mathbf{(R2)}, \mathbf{(R3_\alpha)}$ are satisfied for some $\alpha > 2d$. If there is some Gibbs measure for $\gamma$ that is time-stationary with respect to the dynamics, then there is a constant $c=c(d,\delta,c_*,C,\alpha)>0$ such that for every $\mu\in \mathscr{G}(\gamma)$ and every local function $f:\Omega\to\R$ there is an $R_0 < \infty$ with
    \begin{equation}\label{ineq:massless-lower-bound}
        \text{\rm{Var}}_\mu\left(\mathbb{E}_\mu[f\lvert \mathcal{F}_{B_R^c}]-\mathbb{E}_\mu[f\lvert \mathcal{T}]\right) 
        \geq 
        c \abs{\mu(\mathscr{L}f)}^2 R^{2-d}, \quad R\geq R_0.  
    \end{equation}
\end{theorem}
If $\mu \in \mathscr{G}(\gamma)$ fails to be stationary for the dynamics, then there must be a local function $f:\Omega \to \R$ with $\mu(\mathscr{L}f) \neq 0$ and \eqref{ineq:massless-lower-bound} is a lower bound of massless order: the information which the spins outside of $B_R$ carry about $f$ beyond the tail decays at most like $R^{2-d}$, the decay of the Green's function of the simple random walk. This provides the first mathematical evidence for the predictions made in \cite{chate-grinstein96}. In the examples constructed in \cite{jahnel_class_2014}, the observable $f$ can be chosen to be the cosine of the spin-variable at the origin. 
\medskip 

To explain why we call the scaling $R^{2-d}$ in~\eqref{ineq:massless-lower-bound} \textit{massless}, let us compare with the discrete massless Gaussian free field $\phi = (\phi_x)_{x \in \mathbb{Z}^d}$ in dimensions $d \ge 3$, whose covariance is given by the Green's function $G_{\mathbb{Z}^d}(x,y)$ of the simple random walk $(X_n)_{n \in \N}$. 
If $\phi$ is the discrete GFF with mean $0$, then by tail-triviality also $\mathbb{E}[\phi_0 \mid \mathcal{T}] = 0$ almost surely. Moreover, by the Markov property of the free field, we can write 
\begin{equation*}
    \phi_0 = \phi_0^{B_R} + \mathbb{E}[\phi_0 \mid \mathcal{F}_{B_R^c}],
\end{equation*}
where $\phi_0^{B_R}$ is independent of $\mathcal{F}_{B_R^c}$ and has variance $G_{B_R}(0,0)$, which denotes the Green's function of the simple random walk killed upon exiting $B_R$. Taking variances and applying the strong Markov property at the first exit time $\tau_{B_R^c} := \inf\{n \ge 0 : X_n \notin B_R\}$ yields
\begin{equation*}
\operatorname{Var}\bigl(\mathbb{E}[\phi_0 \mid \mathcal{F}_{B_R^c}] - \mathbb{E}[\phi_0 \mid \mathcal{T}]\bigr)
= G_{\mathbb{Z}^d}(0,0) - G_{B_R}(0,0)
= \mathbb{E}_0\bigl[G_{\mathbb{Z}^d}(X_{\tau_{B_R^c}}, 0)\bigr] \asymp R^{2-d}.
\end{equation*}
Thus,~\eqref{ineq:massless-lower-bound} shows that for any non-stationary Gibbs measure, the point-to-set correlations beyond the tail decay no faster than those of the massless Gaussian free field.

\subsection{Applications to time-translation symmetry breaking}
Let us now see how these structural results about Gibbs measures can be applied to the phenomenon of time-translation symmetry breaking. For technical reasons, we will have to restrict our attention to translation-invariant systems and initial distributions. Mathematically this is of course a loss of generality, but at least the examples constructed in \cite{jahnel_class_2014,jahnel_time-periodic_2024} satisfy these additional assumptions. But let us first make the setup precise. For $x\in\Z^d$, the shift $\theta_x:\Omega \to \Omega$ is given by $(\theta_x \eta)_y := \eta_{y-x}$, and a measure $\mu\in\mathcal{M}_1(\Omega)$ is said to be translation-invariant if $\mu\circ\theta_x^{-1} =\mu$ for every $x \in \Z^d$. We will denote the set of translation-invariant probability measures by $\mathcal{M}_{1,\theta}(\Omega)$ and additionally define $$\mathscr{S}_\theta := \mathscr{S}\cap \mathcal{M}_{1,\theta}(\Omega), \ \mathscr{A}_\theta := \mathscr{A}\cap\mathcal{M}_{1,\theta}(\Omega) \ \text{ and } \ \mathscr{G}_\theta(\gamma) :=\mathscr{G}(\gamma) \cap \mathcal{M}_{1,\theta}(\Omega).$$ In this translation-invariant setting we will say that $\theta$-time-translation symmetry breaking, abbreviated by  $\theta$-TTSB occurs, if $\mathscr{S}_\theta  \subsetneq \mathscr{A}_\theta$, i.e., if there is some translation-invariant initial distribution that has a trajectory with a non-stationary accumulation point. Again, the easiest way in which one can imagine this to happen is if there is a non-trivial time-periodic orbit. 

In addition to the previously introduced assumptions, we will use the following translation-invariance and non-degeneracy conditions. 
\begin{assumptionlist}
    \item[$\mathbf{(S4)}$]The specification $\gamma$ is translation invariant, i.e., for all $\Lambda \Subset \Z^d, x\in \Z^d$ and $\xi,\eta \in \Omega$, 
    \begin{equation*}
        \gamma_{\Lambda+x}\left((\theta_x \xi)_{\Lambda +x}\mid(\theta_x\eta)_{(\Lambda+x)^c}\right)
        =
        \gamma_\Lambda(\xi_\Lambda \mid \eta_{\Lambda^c}). 
    \end{equation*}
    \item[$\mathbf{(R4)}$]The transition rates are translation invariant, i.e., for all $x,y \in \Z^d, j \in \Omega_0$ and $\eta\in \Omega$,
    \begin{equation*}
        c_{x+y}(\theta_y\eta, j) = c_x(\eta, j). 
    \end{equation*}
    \item[$\mathbf{(R5)}$]The minimal positive transition rate is strictly positive, i.e., 
    \begin{equation*}
        \inf\{c_x(\eta,j)\colon x \in\Z^d, j \in \Omega_0, \eta \in \Omega \text{ such that } c_x(\eta,j)>0\} > 0. 
    \end{equation*}
    \item[$\mathbf{(R6)}$] The rates are locally irreducible, i.e., for every $\eta\in \Omega$, every $\Lambda \Subset \Z^d$ and every $\xi_\Lambda \in \Omega_\Lambda$ there are $n\in \N_0$ and configurations $\eta = \eta^{(0)},\eta^{(1)},\dots, \eta^{(n)} = \xi_\Lambda\eta_{\Lambda^c}$ such that, for each $1\leq k\leq n$, we have $\eta^{(k)}=(\eta^{(k-1)})^{x_k,j_k}$ for some $x_k \in \Z^d$ and $j_k \in \Omega_0$ with $c_{x_k}(\eta^{(k-1)}, j_k) > 0$. 
\end{assumptionlist}

Under these additional assumptions we can make use of the following structural result from \cite[Theorem 10]{jahnel_dynamical_2023} telling us that every element of the attractor has to be a Gibbs measure. 

\begin{theorem}[Attractor property]
    Let $d\in \N$ and assume $\mathbf{(S1),(S2),(S3_\alpha),(S4)}$ and $\mathbf{(R1),(R2),(R3_\alpha), (R4), (R5), (R6)}$ hold for some $\alpha>d$. If some $\mu \in \mathscr{G}(\gamma)$ is time-stationary for the dynamics, then $\mathscr{A}_\theta \subset \mathscr{G}_\theta(\gamma)$. 
\end{theorem}

By putting this together with Theorem~\ref{thm:mermin-wagner-type}, we see that in one and two dimensions there can be no time-translation symmetry breaking in $\mathcal{M}_{1,\theta}(\Omega)$. 
\begin{theorem}[Absence of $\theta$-TTSB in $d=1,2$]\label{theorem:no-ttsb}
    Let $d\in \{1,2\}$ and assume that $\mathbf{(S1)}$,$\mathbf{(S2)}$,$\mathbf{(S3_\alpha)}$,$\mathbf{(S4)}$ and $\mathbf{(R1),(R2),(R3_\alpha), (R4), (R5), (R6)}$ hold for some $\alpha\geq2d$. If some $\mu \in \mathscr{G}(\gamma)$ is stationary for the dynamics, then 
    \begin{equation}
        \mathscr{S}_\theta = \mathscr{A}_\theta = \mathscr{G}_\theta(\gamma). 
    \end{equation}
    In particular, there is no $\theta$-TTSB, i.e., for every $\nu \in \mathcal{M}_{1,\theta}(\Omega)$, every local function $f:\Omega \to \R$ and every $\tau>0$, 
    \begin{equation}
        \lim_{t\to\infty}\abs{\nu S_{t+\tau}[f]-\nu S_t[f]} = 0
    \end{equation}
    and every $\nu \in \mathcal{M}_{1,\theta}(\Omega)$ with $\nu = \nu S_\tau$ for some $\tau>0$ is stationary for the dynamics. 
\end{theorem}

Let us stress that this result does not require any high-temperature or weak-interaction assumption and also holds in situations with phase coexistence, i.e., when $\abs{\mathscr{G}(\gamma)}>1$. The examples from \cite{jahnel_class_2014,jahnel_time-periodic_2024} show that neither the restriction on the dimension nor a decay assumption can be dropped. 
\medskip

In dimensions $d\geq3$, time-translation symmetry breaking is not excluded, and as the examples in \cite{jahnel_class_2014} show it is actually possible, but this order in time forces a very strong order in space.  

\begin{theorem}\label{theorem:spatial-consequences}
    Let $d\geq3$ and assume $\mathbf{(S1),(S2),(S3_\alpha),(S4)}$ and $\mathbf{(R1)}$,$\mathbf{(R2)}$,$\mathbf{(R3_\alpha)}$, $\mathbf{(R4)}$, $\mathbf{(R5)}$, $\mathbf{(R6)}$ hold for some $\alpha>2d$. If there is some $\mu \in \mathscr{G}(\gamma)$ that is stationary for the dynamics, then there is a constant $c=c(d,\delta, c_*,C,\alpha)>0$ such that for every $\nu \in \mathscr{A}_\theta \setminus \mathscr{S}_\theta$ and every local function $f:\Omega \to \R$ there is an $R_0<\infty$ with
    \begin{equation*}
        \text{\rm Var}_\nu\left(\mathbb{E}_\nu[f\lvert \mathcal{F}_{B^c_R}]-\mathbb{E}_\nu[f\lvert \mathcal{T}]\right) \geq c \abs{\nu(\mathscr{L}f)}^2 R^{2-d}, \quad R\geq R_0. 
    \end{equation*}
    In particular, this applies to every measure $\nu \in \mathscr{M}_{1,\theta}(\Omega)$ that lies on a non-constant time-periodic orbit. 
\end{theorem}

Let us note that if $\nu \in \mathscr{A}_\theta\setminus \mathscr{S}_\theta$, then there is necessarily a local function $f:\Omega \to \R$ with $\nu(\mathscr{L}f)\neq 0$ to make the lower bound non-trivial. 
The examples constructed in \cite{jahnel_class_2014} satisfy all of the assumptions needed for the above result and the measures on these time-periodic orbits thus also have to satisfy these massless lower bounds. 

\section{Proof strategy}\label{section:proof-strategy}
In this section, we explain the general strategy to prove Theorem~\ref{thm:mermin-wagner-type} and Theorem~\ref{thm:massless}. The full proofs are then given in Section~\ref{section:proofs}. 

Throughout this section we fix $\mu \in \mathscr{G}(\gamma)$ and write $\norm{\cdot}_2$ for the norm of $L^2(\mu)$. For a local function $f:\Omega \to \R$ we write $\text{supp}(f)\Subset \Z^d$ for the set of sites on which $f$ depends. 

\subsection{The Mermin--Wagner-type theorem}\label{sec:mermin-wagner-strategy}
We want to show that $\mu$ is stationary for the dynamics. For this, we need to prove that $\mu(\mathscr{L}f)=0$ for all local functions $f:\Omega \to \R$. We have access to the specification $\gamma$ and the transition rates, but only indirectly to $\mu$ and $f$. We therefore want to rewrite $\mu(\mathscr{L}f)$ in terms of objects we can analyze more easily. 
\subsubsection{Time reversal and integration by parts}
The first key idea is to view the update of a spin at site $x$ as the action of a differential operator and integrating by parts. In some proofs of the classical Mermin--Wagner theorem, it is convenient to rotate both forward and backwards. Similarly, it is also helpful in this situation to have a forward and a backward version of the dynamics at hand. The backward version has the time-reversed rates given by 
\begin{equation}
    \hat{c}_x(\eta,\xi_x) := c_x(\xi_x\eta_{x^c}, \eta_x)\frac{\gamma_x(\xi_x\lvert \eta_{x^c})}{\gamma_x(\eta_x\lvert \eta_{x^c})}, \quad x \in \Z^d, \xi_x \in \Omega_0,
\end{equation}
which are well-defined by assumption $\mathbf{(S2)}$ and were to the author's knowledge first considered in this setting in \cite{kunsch_non_1984}. We write 
\begin{equation}
    c_x(\eta) := \sum_{\xi_x \in \Omega_0}c_x(\eta, \xi_x), \quad \hat{c}_x(\eta) := \sum_{\xi_x \in \Omega_0}\hat{c}_x(\eta, \xi_x)
\end{equation}
for the total rate at site $x$ of the forward and the backward dynamics. The following lemma provides the integration by parts formula and a conditional version of the \textit{switching lemma} from \cite{jahnel_dynamical_2023}. 

\begin{lemma}[Conditional switching lemma]\label{lemma:conditional-switching-lemma}
    Let $\mu \in \mathscr{G}(\gamma)$. For bounded measurable functions $f,g:\Omega\to\R$ and every $x \in \Z^d$, $\mu$-almost surely, 
    \begin{equation}\label{eqn:conditional-switching}
        \sum_{\xi_x\in \Omega_0}\mathbb{E}_\mu\left[c_x(\cdot, \xi_x)f(\cdot)g(\xi_x \cdot_{x^c})\lvert \mathcal{F}_{x^c}\right] 
        =
        \sum_{\xi_x\in \Omega_0}\mathbb{E}_\mu\left[\hat{c}_x(\cdot, \xi_x)f(\xi_x\cdot_{x^c})g(\cdot)\lvert \mathcal{F}_{x^c}\right]. 
    \end{equation}
    In particular, 
    \begin{enumerate}
        \item for every bounded $\mathcal{F}_{x^c}$-measurable function $g:\Omega \to \R$
        \begin{equation}\label{eqn:conditional-centering}
            \mu\left(g(c_x -\hat{c}_x)\right) = 0, 
        \end{equation}
        \item and for every local function $f:\Omega \to \R$ and every finite set $\Lambda \supset \text{\rm supp}(f)$, 
        \begin{equation}\label{eqn:integration-by-parts}
            \mu(\mathscr{L}f) 
            =
            -
            \sum_{x\in \Lambda}\mu\left(f(c_x-\hat{c}_x)\right)
        \end{equation}
    \end{enumerate}
\end{lemma}

Thus, even without detailed balance the quantity $c_x-\hat{c}_x$ is centered given the spins outside of $x$ by \eqref{eqn:conditional-centering} and additionally we have the integration-by-parts rule \eqref{eqn:integration-by-parts} that allows us to get the ``derivatives'' away from $f$ and express $\mu(\mathscr{L}f)$ purely in terms that we have control over. 

\subsubsection{Inserting weights and expanding the square}
By Lemma~\ref{lemma:conditional-switching-lemma} the terms $\mu(f(c_x-\hat{c}_x))$ for $x\notin \text{\rm supp}(f)$ vanish, so \eqref{eqn:integration-by-parts} remains true if we multiply the terms $(c_x-\hat{c}_x)$ for $x\notin \text{\rm supp}(f)$ by arbitrary weights, just as a spin wave in the classical Mermin--Wagner argument may take arbitrary values away from the support of the observable. More precisely, if $w:\Z^d \to \R$ is finitely supported with $w\lvert_{\text{\rm supp}(f)} \equiv 1$, then Lemma~\ref{lemma:conditional-switching-lemma} implies 
\begin{equation}
    \mu(\mathscr{L}f) 
    =
    -
    \sum_{x\in \Z^d}w(x) \mu\left(f(c_x - \hat{c}_x)\right). 
\end{equation}
By using the Cauchy--Schwarz inequality we obtain 
\begin{equation}
    \abs{\mu(\mathscr{L}f)}^2 \leq \norm{f}^2_{2}\norm{\sum_{x\in \Z^d}w(x)(c_x-\hat{c}_x)}^2_2
\end{equation}
To close the argument, we have to show that the second factor can be made small by optimizing over the choice of $w$. For this, we first expand the square and use the basic algebraic rule 
\begin{equation*}
    2w(x)w(y) = w(x)^2 + w(y)^2 - (w(x)-w(y))^2
\end{equation*}
to obtain 
\begin{equation}\label{eqn:expanding-square}
    \begin{split}
        \norm{\sum_{x\in \Z^d}w(x)(c_x-\hat{c}_x)}^2_2 
        =
        &\sum_{x,y\in \Z^d}w(x)w(y)\mu\left((c_x-\hat{c}_x)(c_y-\hat{c}_y)\right)
        \\
        =&-\frac{1}{2}\sum_{x,y\in \Z^d}(w(x)-w(y))^2\mu\left((c_x-\hat{c}_x)(c_y-\hat{c}_y)\right)
        \\
        &+\frac{1}{2}\sum_{x,y\in \Z^d}(w(x)^2+w(y)^2)\mu((c_x-\hat{c}_x)(c_y-\hat{c}_y)).
    \end{split}
\end{equation}
The first sum resembles a Dirichlet energy of $w$ if the covariances $\mu\left((c_x-\hat{c}_x)(c_y-\hat{c}_y)\right)$ can be bounded by a function of the distance $\abs{x-y}_\infty$. The second sum is an error term that needs to be dealt with separately. We will see that it actually cancels out completely, which is similar to the situation in some proofs of the classical Mermin--Wagner theorem where forward and backward rotations are combined to cancel out the first order terms, see e.g. \cite{friedli_statistical_2017}. 
\subsubsection{Bounding the covariances}
For a function $h:\Omega\to \R$, a site $z \in \Z^d$, and $j \in \Omega_0$ we write 
\begin{equation*}
    \nabla_z^jh(\eta) := h(j\eta_{z^c})-h(\eta), \quad \eta \in \Omega. 
\end{equation*}
By the conditional switching lemma we can rewrite the covariances as 
\begin{equation}\label{eqn:freezing-identity}
    \mu\left((c_x-\hat{c}_x)(c_y-\hat{c}_y)\right) 
    =
    -
    \mu\left((c_x-\hat{c}_x)\nabla^1_x(c_y-\hat{c}_y)\right),
\end{equation}
where $1\in \Omega_0$ is an arbitrary choice, any other fixed value would also work. The advantage of \eqref{eqn:freezing-identity} is that we can now control the covariance in terms of the dependence of $c_y-\hat{c}_y$ on the spin at $x$. 


\begin{lemma}[Covariance bounds]\label{lemma:covariance-bounds}
    There is a constant $C'>0$ such that for all $x,y \in \Z^d$ we have 
    \begin{equation}
        \abs{\mu\left((c_x-\hat{c}_x)(c_y-\hat{c}_y)\right)}
        \leq
        \mu\left(\abs{(c_x-\hat{c}_x)\nabla^1_x(c_y-\hat{c}_y)}\right)
        \leq C'(1+\abs{x-y}_\infty)^{-\alpha}. 
    \end{equation}
\end{lemma}

Therefore, the first summand on the right-hand side of \eqref{eqn:expanding-square} can be estimated by the Dirichlet energy $\mathcal{E}_J(w)$ of $w$ with respect to the random walk with the symmetric and summable kernel $J(x) = C'(1+\abs{x}_\infty)^{-\alpha}$, i.e., 
\begin{equation}\label{eqn:dirichlet-form}
    -\frac{1}{2}\sum_{x,y\in \Z^d}(w(x)-w(y))^2\mu\left((c_x-\hat{c}_x)(c_y-\hat{c}_y)\right)
    \leq 
    \frac{1}{2}\sum_{x,y\in \Z^d}(w(x)-w(y))^2 J(x-y) =: \mathcal{E}_J(w).
\end{equation}
It remains to get a grip on the error term, i.e., the second summand in \eqref{eqn:expanding-square}. 
\subsubsection{Cancellations via global balance}
For motivational purposes, let us briefly go to finite state spaces and consider an interacting particle system with transition rates $(c_x(\cdot, \xi_x))_{x\in \Lambda, \xi_x \in \Omega_0}$ in a finite volume $\Lambda \Subset \Z^d$ .
In this setting, a probability measure $\mu$ on $\Omega_\Lambda$ is time-stationary with respect to the dynamics if and only if it satisfies 
\begin{align*}
    \forall \eta_\Lambda \in \Omega_\Lambda: 
    \quad 
    \sum_{x \in \Lambda}\sum_{\xi_x \in \Omega_0}\mu(\eta_\Lambda) c_x(\eta_\Lambda, \xi_x) 
    =
    \sum_{x \in \Lambda}\sum_{\xi_x\in\Omega_0}\mu(\xi_x \eta_{\Lambda \setminus \{x\}})c_x(\xi_x\eta_{\Lambda \setminus \{x\}}, \eta_x),
\end{align*}
which we can rewrite as 
\begin{align}\label{time-reversal-motivation-1}
    \forall \eta_\Lambda \in \Omega_\Lambda: 
    \quad 
    \sum_{x \in \Lambda}(c_x(\eta_\Lambda) - \hat{c}_x(\eta_\Lambda))
    =
    0, 
\end{align}
where in this finite-volume version, the  time-reversal rates are defined by 
\begin{equation*}
    \hat{c}_x(\eta_\Lambda,\xi_x) := c_x(\xi_x\eta_{\Lambda \setminus \{x\}}, \eta_x)\frac{\mu(\xi_x \eta_{\Lambda \setminus \{x\}})}{\mu(\eta_\Lambda)}.
\end{equation*}
Even under very strong regularity assumptions on the transition rates and the specification, the identity \eqref{time-reversal-motivation-1} cannot be made sense of in infinite volumes, because the series on the left-hand side will not be absolutely convergent. 
As it turns out, in finite volumes stationarity of $\mu$ is also equivalent to 
\begin{align}\label{motivation-oscillation-equation}
    \forall \eta_\Lambda \in \Omega_\Lambda \ \forall z \in \Lambda \ \forall i \in  \set{1,\dots,q}: 
    \quad 
    \sum_{x \in \Lambda}\nabla^i_z(c_x-\hat{c}_x)(\eta_\Lambda) = 0, 
\end{align}
and this can be made sense of in infinite volumes. 
The utility of the identity \eqref{motivation-oscillation-equation} in infinite volumes was first noticed in \cite{kunsch_non_1984} for interacting particle systems with binary local state spaces and later extended to the present setting in \cite{jahnel_dynamical_2023}. 

Combining this with \eqref{eqn:freezing-identity} implies that the  error term cancels out completely.
\begin{lemma}[Exact cancellations]\label{lemma:exact-cancellations}
    For all $y \in \Z^d$ we have 
    \begin{equation}
        \sum_{x\in \Z^d}\mu\left((c_x-\hat{c}_x)(c_y-\hat{c}_y)\right) = 0,
    \end{equation}
    where the series converges absolutely. 
\end{lemma}

\subsubsection{Assembling the proof of the Mermin--Wagner-type theorem}
With all of these intermediate steps in place, we can now assemble the proof of our first main result. We mainly have to put together all of the previously derived inequalities and then optimize over the choice of profile $w$. This bounds $\mu(\mathscr{L}f)$ in terms of the capacity of the finite set $\text{\rm supp}(f)$ which vanishes if the random walk with kernel $J$ is recurrent. But this is the case for $\alpha \geq 2d$, see e.g. \cite{Baeumler}. 
\begin{proof}[Proof of Theorem~\ref{thm:mermin-wagner-type}]
    For $\mu \in \mathscr{G}(\gamma)$ and any local observable $f:\Omega \to\R$ we can combine the integration-by-parts formula with weights and the Cauchy--Schwarz inequality to get 
    \begin{equation}
        \abs{\mu(\mathscr{L}f)}^2 \leq \norm{f}_2^2 \norm{\sum_{x\in\Z^d}w(x)(c_x-\hat{c}_x)}_2^2. 
    \end{equation}
    Expanding the square in the second factor and doing the algebraic substitution as before yields 
    \begin{equation}
    \begin{split}
        \norm{\sum_{x\in\Z^d}w(x)(c_x-\hat{c}_x)}_2^2
        =
        &-\frac{1}{2}\sum_{x,y\in\Z^d}(w(x)-w(y))^2\mu((c_x-\hat{c}_x)(c_y-\hat{c}_y))
        \\
        &+\frac{1}{2}\sum_{x,y\in \Z^d}(w(x)^2+w(y)^2)\mu((c_x-\hat{c}_x)(c_y-\hat{c}_y)).
        \end{split}
    \end{equation}
    By Lemma~\ref{lemma:exact-cancellations} the second summand on the right-hand side is equal to zero and by using Lemma~\ref{lemma:covariance-bounds} we get
    \begin{equation}
        \abs{\mu(\mathscr{L}f)}^2
        \leq 
        \norm{f}_2^2 \mathcal{E}_J(w),
    \end{equation}
    with the Dirichlet form $\mathcal{E}_J$ defined in \eqref{eqn:dirichlet-form}. We can now take the infimum over all compactly supported $w:\Z^d\to\R$ with $w\lvert_{\text{\rm supp}(f)}\equiv 1$ to obtain 
    \begin{equation}
        \abs{\mu(\mathscr{L}f)}^2
        \leq 
        \norm{f}_2^2
        \text{cap}_J(\text{supp}(f)).
    \end{equation}
    But since $\alpha\geq2d$, the random walk with transition kernel $J$ is recurrent in $d=1,2$, see e.g. \cite{Baeumler}, and thus the capacity $\text{cap}_J(A)$ of any finite subset $A\Subset \Z^d$ vanishes. Thus, $\mu(\mathscr{L}f) = 0$ for all local observables $f:\Omega \to \R$ and this implies that $\mu$ is a stationary measure for the dynamics.  
\end{proof}
\subsection{The massless lower bounds}
As a starting point, the conditional switching lemma applied to the $\mathcal{F}_{x^c}$-measurable function $\mathbb{E}_\mu[f\lvert \mathcal{T}]$ implies the following improved version of the integration by parts formula \eqref{eqn:integration-by-parts}.
\begin{lemma}\label{lemma:tail-orthogonality}
    Let $f:\Omega\to\R$ be a local function and $w:\Z^d\to\R$ finitely supported with $w\lvert_{\text{\rm supp}(f)}\equiv 1$. Then 
    \begin{equation}
        \mu(\mathscr{L}f) 
        =
        -
        \mathbb{E}_\mu\left[(f-\mathbb{E}_\mu[f\lvert \mathcal{T}])\sum_{x\in\Z^d}w(x)(c_x-\hat{c}_x)\right]. 
    \end{equation}
\end{lemma}

Once we have this, we can add and subtract the conditional expectation $\mathbb{E}_\mu[f\lvert\mathcal{F}_{B_R^c}]$  and use the triangle inequality to get
\begin{equation}\label{ineq:main-plus-error}
    \abs{\mu(\mathscr{L}f)}
    \leq 
    \abs{
    \mathbb{E}_\mu\left[(\mathbb{E}_\mu[f\lvert\mathcal{F}_{B_R^c}]-\mathbb{E}_\mu[f\lvert \mathcal{T}])g\right]}
    + \abs{\mathbb{E}_\mu\left[(f-\mathbb{E}_\mu[f\lvert \mathcal{F}_{B_R^c}])g\right]},
\end{equation}
where $g:=\sum_{x\in \Z^d}w(x)(c_x-\hat{c}_x)$. The first summand we can again treat as in Section~\ref{sec:mermin-wagner-strategy} to get the bound 
\begin{equation}
\begin{split}
    \abs{\mathbb{E}_\mu\left[(\mathbb{E}_\mu[f\lvert\mathcal{F}_{B_R^c}]-\mathbb{E}_\mu[f\lvert \mathcal{T}])g\right]}
    &\leq 
    \norm{\mathbb{E}_\mu[f\lvert\mathcal{F}_{B_R^c}]-\mathbb{E}_\mu[f\lvert \mathcal{T}]}_2\norm{g}_2
    \\
    &\leq 
    \norm{\mathbb{E}_\mu[f\lvert\mathcal{F}_{B_R^c}]-\mathbb{E}_\mu[f\lvert \mathcal{T}]}_2 \mathcal{E}_J(w)^{1/2}. 
    \end{split}
\end{equation}
So to obtain the lower bound claimed in Theorem~\ref{thm:massless} we still have to choose a particular weight $w$ and deal with the error term, i.e., the second summand in \eqref{ineq:main-plus-error}. 
Let us first focus on the error term. For this, note that for any $\mathcal{F}_{B_R^c}$-measurable function $h:\Omega\to\R$ we have by definition of the conditional expectation
\begin{equation*}
    \mathbb{E}_\mu[(f-\mathbb{E}_\mu[f\lvert\mathcal{F}_{B_R^c}])h] = 0. 
\end{equation*}
So if we choose some fixed reference configuration $\xi \in \Omega$ and define the $\mathcal{F}_{B_R^c}$-measurable function $\Tilde{g}(\eta) := g(\xi_{B_R}\eta_{B_R^c})$, then the error term can be rewritten and estimated via 
\begin{equation}
\begin{split}
    \abs{\mathbb{E}_\mu\left[(f-\mathbb{E}_\mu[f\lvert \mathcal{F}_{B_R^c}])g\right]}
    &=
    \abs{\mathbb{E}_\mu\left[(f-\mathbb{E}_\mu[f\lvert \mathcal{F}_{B_R^c}])(g-\Tilde{g})\right]}
    \\
    &\leq 
    2\norm{f}_\infty \norm{g-\Tilde{g}}_\infty
    \\
    &\leq 
    2\norm{f}_\infty \sum_{x\in B_R}\delta_x g, 
\end{split}
\end{equation}
where the last step follows from a telescoping argument. The sum over the oscillations of $g$ can again be controlled by using the global balance equation from \cite{jahnel_dynamical_2023}. 

\begin{lemma}\label{lemma:error-estimate}
    For $w:\Z^d\to[0,1]$ that are finitely supported and constantly equal to $1$ on $B_{2R}$ we get 
    \begin{equation}
        \sum_{x\in B_R}\delta_x g \leq C' \abs{B_R}\sum_{\abs{z}_\infty>R}(1+\abs{z}_\infty)^{-\alpha}
    \end{equation}
    for some constant $C'>0$. 
\end{lemma}

The sum on the right-hand side scales like $R^{d-\alpha}$ and thus the contribution of the error term scales like $R^{2d-\alpha}$ which goes to $0$ as $R\to \infty$ if $\alpha>2d$. In particular, if $\abs{\mu(\mathscr{L}f)}>0$, then it is smaller than $\abs{\mu(\mathscr{L}f)}/2$ for sufficiently large $R$. Hence we can bring it to the left-hand side in \eqref{ineq:main-plus-error} to get
\begin{equation}
    \frac{1}{2}\abs{\mu(\mathscr{L}f)} \leq \norm{\mathbb{E}_\mu[f\lvert\mathcal{F}_{B_R^c}]-\mathbb{E}_\mu[f\lvert \mathcal{T}]}_2 \mathcal{E}_J(w)^{1/2},
\end{equation}
where we still have the option to optimize over all weight functions $w:\Z^d\to [0,1]$ that are constantly equal to $1$ on $B_{2R}$ to make the Dirichlet energy $\mathcal{E}_J(w)$ as small as possible. To make our life a little easier, we just choose one particular piecewise linear profile $w_R$ that is good enough for our purposes:
\begin{equation}
    w_R(x) := \min\{1,\max\{0, \frac{4R-\abs{x}_\infty}{2R}\}\}, \quad x\in \Z^d. 
\end{equation}
The Dirichlet energy of this profile can be estimated as follows. 
\begin{lemma}\label{lemma:energy-estimate}
    There is a constant $C'>0$ such that for every $R\in\N$ we have 
    \begin{equation}
        \mathcal{E}_J(w_R) \leq C' R^{d-2}. 
    \end{equation}
\end{lemma}

With this technical estimate at hand, we can finally assemble the full proof of our second main result. 

\begin{proof}[Proof of Theorem~\ref{thm:massless}]
    If $\mu(\mathscr{L}f) = 0$ there is nothing to show and the lower bound holds trivially, so we only have to consider the case when $\mu(\mathscr{L}f)\neq 0$. Putting together the estimates derived during the course of this section we first get 
    \begin{equation}
        \begin{split}
            \abs{\mu(\mathscr{L}f)} 
            &\leq 
            \abs{
        \mathbb{E}_\mu\left[(\mathbb{E}_\mu[f\lvert\mathcal{F}_{B_R^c}]-\mathbb{E}_\mu[f\lvert \mathcal{T}])g\right]}
        + \abs{\mathbb{E}_\mu\left[(f-\mathbb{E}_\mu[f\lvert \mathcal{F}_{B_R^c}])g\right]}
        \\
        &\leq
        \text{Var}_\mu\left(\mathbb{E}_\mu[f\lvert \mathcal{F}_{B_R^c}]-\mathbb{E}_\mu[f\lvert \mathcal{T}]\right)^{1/2}\mathcal{E}_J(w_R)^{1/2} + 2\norm{f}_\infty \sum_{x\in B_R}\delta_x g. 
        \end{split}
    \end{equation}
 Since we assumed that $\abs{\mu(\mathscr{L}f)}>0$ we can choose $R_0$ sufficiently large so that $B_{R_0}$ contains the support of $f$ and
    \begin{equation*}
        2\norm{f}_\infty \sum_{x\in B_R}\delta_x g \leq \frac{1}{2}\abs{\mu(\mathscr{L}f)}, \quad R\geq R_0. 
    \end{equation*}
    Then we can subtract it from both sides of the inequality to get 
    \begin{equation}
        \frac{1}{2}\abs{\mu(\mathscr{L}f)}
        \leq 
        \text{Var}_\mu\left(\mathbb{E}_\mu[f\lvert \mathcal{F}_{B_R^c}]-\mathbb{E}_\mu[f\lvert \mathcal{T}]\right)^{1/2}\mathcal{E}_J(w_R)^{1/2} 
    \end{equation}
    for all $R\geq R_0$.
    Plugging in the estimate for the Dirichlet energy of $w_R$, rearranging, and squaring both sides implies 
    \begin{equation}
        C' \abs{\mu(\mathscr{L}f)}^2 R^{2-d} \leq \text{Var}_\mu\left(\mathbb{E}_\mu[f\lvert \mathcal{F}_{B_R^c}]-\mathbb{E}_\mu[f\lvert \mathcal{T}]\right),
    \end{equation}
    for some constant $C'>0$ and all $R\geq R_0$, as claimed. 
\end{proof}

\section{Extensions and future directions}\label{section:extension-outlook}
\subsection{More general graphs} Inspecting the proof of Theorem~\ref{thm:mermin-wagner-type} shows that the lattice structure of $\Z^d$ enters only through the recurrence of the random walk. We therefore directly obtain the following generalisation to more general graphs. \medskip 

For this, let $V$ be a countable set, and let $k\colon V\times V\to[0,\infty)$ be symmetric with $\sup_{x\in V}\sum_{y\in V}k(x,y)<\infty$ and such that the network with conductances $k$ is connected. Consider single-site rates $(c_x(\cdot,\cdot))_{x\in V}$ and a specification $\gamma$ on $\Omega_0^V$ which satisfy (appropriately formulated versions of) the assumptions $\mathbf{(S1)}$, $\mathbf{(S2)}$, $\mathbf{(R1)}$, $\mathbf{(R2)}$ and are such that there is a constant $C>0$ with 
\begin{equation}\label{ineq:graph-dominance-assumption}
\sum_{j=1}^q\delta_z\bigl(c_x(\cdot,j)\bigr)+\sum_{i=1}^q\delta_z\bigl(\gamma_x(i\mid\cdot\,)\bigr)\leq C k(x,z)
 \qquad\text{for all }x\neq z.
\end{equation}

\begin{theorem}
    In the setting outlined above, assume $\mathbf{(S1)}$, $\mathbf{(S2)}$, $\mathbf{(R1)}$, $\mathbf{(R2)}$ and \eqref{ineq:graph-dominance-assumption} hold. Additionally, assume the random walk with transition probabilities proportional to the kernel $k(\cdot,\cdot)$ is recurrent. If one Gibbs measure $\mu \in \mathscr{G}(\gamma)$ is stationary for the dynamics with transition rates $(c_x(\cdot,\cdot))_{x\in V}$, then all Gibbs measures in $\mathscr{G}(\gamma)$ are stationary for the dynamics. 
\end{theorem}

We conjecture that, in this recurrent setting, time-translation symmetry cannot be broken at all, even without translation invariance and without the technical assumption that some stationary measure is a Gibbs measure. 

\begin{conjecture}
    Let $V$ be a countable set of sites and consider uniformly bounded continuous transition rates $(c_x(\cdot,\cdot))_{x\in V}$ such that the interacting particle system with these rates is well-defined and that there is a constant $C>0$ with
    \begin{equation}
    \sum_{\xi_x\in \Omega_0}\delta_z \left(c_x(\cdot, \xi_x)\right) \leq C k(x,z)
 \qquad\text{for all }x\neq z
    \end{equation}
    for some symmetric and uniformly summable kernel $k:V\times V\to [0,\infty)$ as above. If the random walk with transition kernel $k$ is recurrent, then the interacting particle system with transition rates $(c_x(\cdot,\cdot))_{x\in V}$ cannot break the time-translation symmetry. In particular, there can be no time-periodic orbits. 
\end{conjecture}

For the classical Mermin--Wagner theorem, the corresponding result that only relies on the recurrence of the simple random walk on the graph is due to \cite{cassi_phase_1992,merkl_recurrent_1994}. The latter work was a major inspiration for this article. \medskip 

\subsection{From single-site dynamics to larger update regions}
The proofs also extend to interacting particle systems where multiple sites can be updated at the same time. For this,  let $m\in \N$ and $D_1,\ldots,D_m\Subset\Z^d$ be finite sets containing the origin, no two of which are translates of each other, and let
\begin{equation*}
 \calD :=\set{x+D_i\colon x\in\Z^d,\ 1\leq i\leq m}
\end{equation*}
 be the set of \textit{update regions}. With this notation, every $\Delta\in\calD$ has a unique representation $\Delta=x+D_i$. For $\Delta\in\calD$ and $\xi_\Delta\in\Omega_\Delta$, the rate $c_\Delta(\eta,\xi_\Delta)\geq0$ is the rate at which the spins in $\Delta$ are replaced by $\xi_\Delta$ when the system is currently in state $\eta$. For notational convenience we set $c_\Delta(\cdot,\cdot) \equiv 0$ if $\Delta \notin \mathcal{D}$. The generator corresponding to this choice of transition rates acts on local functions by
\begin{equation*}
\mathscr{L}f(\eta):=\sum_{\Delta\Subset \Z^d}\sum_{\xi_\Delta\in\Omega_\Delta}c_\Delta(\eta,\xi_\Delta)\bigl[f(\xi_\Delta\eta_{\Delta^c})-f(\eta)\bigr], \quad \eta \in \Omega. 
\end{equation*}
In this more general setting, we have to replace $\mathbf{(R1)}$--$\mathbf{(R3_\alpha)}$ and $\mathbf{(S3_\alpha)}$ by the following conditions:
\begin{assumptionlist}
\item[$\mathbf{(R1')}$] For every $\Delta\Subset \Z^d$ and $\xi_\Delta\in\Omega_\Delta$, the function $\eta\mapsto c_\Delta(\eta,\xi_\Delta)$ is continuous.
\item[$\mathbf{(R2')}$] $c_*:=\sup_{\Delta\in\calD}\sum_{\xi_\Delta}\norm{c_\Delta(\cdot,\xi_\Delta)}_\infty<\infty$.
\item[$\mathbf{(R3'_\alpha)}$] $\sum_{\xi_\Delta}\delta_z\bigl(c_\Delta(\cdot,\xi_\Delta)\bigr)\leq C(1+\text{dist}_\infty(z,\Delta))^{-\alpha}$ for all $\Delta\in\calD$ and $z\notin\Delta$.
\item[$\mathbf{(S3'_\alpha)}$] $\sum_{\sigma_\Delta}\delta_z\bigl(\gamma_\Delta(\sigma_\Delta\mid\cdot\,)\bigr)\leq C(1+\text{dist}_\infty(z,\Delta))^{-\alpha}$ for all $\Delta\in\calD$ and $z\notin\Delta$.
\end{assumptionlist}
The assumptions $\mathbf{(R1')}$, $\mathbf{(R2')}$ and $\mathbf{(R3'_\alpha)}$ with $\alpha>d$ again imply that the dynamics are well-defined by ~\cite[Theorem~I.3.9]{liggett_interacting_2005}. \medskip 

\begin{theorem}\label{thm:general}
Assume $\mathbf{(S1)}$, $\mathbf{(S2)}$, $\mathbf{(S3'_\alpha)}$ and $\mathbf{(R1')}$, $\mathbf{(R2')}$, $\mathbf{(R3'_\alpha)}$, and assume that some $\mu \in \mathscr{G}(\gamma)$ is stationary for the dynamics.
\begin{enumerate}[i.]
\item If $d\in\{1,2\}$ and $\alpha\geq2d$, then every $\nu\in\mathscr{G}(\gamma)$ is stationary.
\item If $d\geq3$ and $\alpha>2d$, then there is a constant $c=c(d,q,\delta,c_*,C,\alpha,D_1,\dots,D_m)>0$ such that, for every $\nu\in\mathscr{G}(\gamma)$ and every local function $f$, the bound~\eqref{ineq:massless-lower-bound} holds for all sufficiently large integers $R$.
\end{enumerate}
\end{theorem}

Given the proof strategy of Section~\ref{section:proof-strategy} for single-site updates, the proof of Theorem~\ref{thm:general} is an easy exercise or a single prompt to the reader's favourite large language model. The attractor property~\cite[Theorem~10]{jahnel_dynamical_2023} is already formulated for arbitrary update regions of this type, so Theorems~\ref{theorem:no-ttsb} and~\ref{theorem:spatial-consequences} extend to translation-invariant rates and specifications with such update regions, when appropriate versions of $\mathbf{(S4)}$ and $\mathbf{(R4)}$--$\mathbf{(R6)}$ hold, see ~\cite{jahnel_dynamical_2023}.

\section{Proofs}\label{section:proofs}
\subsection{The conditional switching lemma}
The proof of this conditional extension of \cite[Lemma 12]{jahnel_dynamical_2023} is implicitly already contained in the original reference, but we provide the argument to remain self-contained. 
\begin{proof}[Proof of Lemma~\ref{lemma:conditional-switching-lemma}]
    For bounded and measurable $f,g:\Omega\to \R$ and fixed $\xi_x \in \Omega_0$ the maps 
    \begin{equation*}
        \Omega \ni \omega \mapsto g(\xi_x \omega_{x^c}) \in \R, \quad \Omega \ni \omega \mapsto f(\xi_x \omega_{x^c}) \in \R,
    \end{equation*}
    are $\mathcal{F}_{x^c}$-measurable. Therefore, we can use that $\gamma$ is a version of the local conditional distribution of $\mu$ and the definition of the time-reversal rates $\hat{c}$ to obtain the almost sure identity
    \begin{equation}
        \begin{split}
            \mathbb{E}_\mu[c_x(\cdot, \xi_x)f(\cdot)g(\xi_x \cdot_{x^c})\lvert \mathcal{F}_{x^c}](\omega)
            &=
            g(\xi_x \omega_{x^c}) \mathbb{E}_\mu[c_x(\cdot, \xi_x)f(\cdot)\lvert \mathcal{F}_{x^c}](\omega) 
            \\
            &=
            g(\xi_x\omega_{x^c})\sum_{\zeta_x \in \Omega_0}\gamma_x(\zeta_x\lvert \omega_{x^c})c_x(\zeta_x\omega_{x^c},\xi_x)f(\zeta_x\omega_{x^c})
            \\
            &=
            g(\xi_x\omega_{x^c}) \sum_{\zeta_x\in \Omega_0}\gamma_x(\xi_x\lvert\omega_{x^c})\hat{c}_x(\xi_x\omega_{x^c},\zeta_x)f(\zeta_x\omega_{x^c}). 
        \end{split}
    \end{equation}
    We can now sum this identity over $\xi_x\in \Omega_0$, exchange the order of summation and apply the same arguments as above in reverse, with $f$ taking the role of $g$ and vice versa, to obtain the $\mu$-almost sure identity 
    \begin{equation*}
        \sum_{\xi_x\in \Omega_0}\mathbb{E}_\mu[c_x(\cdot, \xi_x)f(\cdot)g(\xi_x\cdot_{x^c})\lvert \mathcal{F}_{x^c}]
        =
        \sum_{\xi_x\in \Omega_0}\mathbb{E}_\mu[\hat{c}_x(\cdot, \xi_x)f(\xi_x\cdot_{x^c})g(\cdot)\lvert \mathcal{F}_{x^c}].
    \end{equation*}
    This proves the first claimed identity \eqref{eqn:conditional-switching}. Using this with $f\equiv 1$ and bounded $\mathcal{F}_{x^c}$-measurable $g$ yields \eqref{eqn:conditional-centering} by subtracting the right-hand-side from the left-hand-side. For the integration-by-parts identity \eqref{eqn:integration-by-parts} we can again use \eqref{eqn:conditional-switching} with $f\equiv 1$. 
\end{proof}
\subsection{Covariance bounds}
The covariance bound is mostly based on analytic estimates on the dependence of the rates $c_x$ and $\hat{c}_x$ on the spins at distant sites $y$. In a slightly less precise form, they already appear in \cite[Lemma 14]{jahnel_dynamical_2023}. 
\begin{proof}[Proof of Lemma~\ref{lemma:covariance-bounds}]
   Let $x,y\in \Z^d$. First note that if $x=y$, we can estimate both factors by their supremum which is uniformly bounded by $\mathbf{(R2)},\mathbf{(S2)}$ and absorb this in the constant $C'$. So it suffices to consider the case $x\neq y$.  Recall that as stated in \eqref{eqn:freezing-identity} we can use the conditional centering property \eqref{eqn:conditional-centering} to write 
   \begin{equation}
       \mu\left((c_x-\hat{c}_x)(c_y-\hat{c}_y)\right) 
    =
    -
    \mu\left((c_x-\hat{c}_x)\nabla^1_x(c_y-\hat{c}_y)\right).
   \end{equation}
   Now we use the rough but simple bound 
   \begin{equation}
       \mu\left(\abs{(c_x-\hat{c}_x)\nabla^1_x(c_y-\hat{c}_y)}\right)
       \leq 
       \norm{c_x-\hat{c}_x}_\infty (\delta_x c_y + \delta_x \hat{c}_y). 
   \end{equation}
   Assumptions $\mathbf{(S2)}$ and $\mathbf{(R2)}$ allow us to bound
   \begin{equation}
       \norm{c_x-\hat{c}_x}_\infty \leq \frac{c_*}{\delta}. 
   \end{equation}
   Another direct consequence of $\mathbf{(R3_\alpha)}$ is the upper bound
   \begin{equation}
       \delta_x c_y \leq C(1+\abs{x-y}_\infty)^{-\alpha}. 
   \end{equation}
   For the time-reversed rates we can first use an elementary algebraic manipulation to see that for any $j\in \Omega_0$ and $y\neq x$
   \begin{equation}\label{proof:variance-bound-elementary-decomposition}
   \begin{split}
       \hat{c}_y(\eta^{x,j}, \xi_y) -\hat{c}_y(\eta,\xi_y) 
       =&
       c_y(\xi_y \eta_{y^c}^{x,j},\eta_y)\frac{\gamma_y(\xi_y\lvert \eta_{y^c}^{x,j})}{\gamma_y(\eta_y\lvert \eta_{y^c}^{x,j})}
       -
       c_y(\xi_y \eta_{y^c},\eta_y)\frac{\gamma_y(\xi_y\lvert \eta_{y^c})}{\gamma_y(\eta_y\lvert \eta_{y^c})}
       \\
       =&
       \left(c_y(\xi_y \eta_{y^c}^{x,j},\eta_y)-c_y(\xi_y \eta_{y^c},\eta_y)\right)\frac{\gamma_y(\xi_y\lvert \eta_{y^c}^{x,j})}{\gamma_y(\eta_y\lvert \eta_{y^c}^{x,j})}
       \\
       &+c_y(\xi_y \eta_{y^c},\eta_y)\left(\frac{\gamma_y(\xi_y\lvert \eta_{y^c}^{x,j})}{\gamma_y(\eta_y\lvert \eta_{y^c}^{x,j})}-\frac{\gamma_y(\xi_y\lvert \eta_{y^c})}{\gamma_y(\eta_y\lvert \eta_{y^c})}\right). 
       \end{split}
   \end{equation}
   This allows us to estimate the two summands on the right-hand side separately. For the first one, we get from $\mathbf{(S2)}$ and $\mathbf{(R3_\alpha)}$ 
   \begin{equation}\label{proof:variance-bound-first-term}
       \abs{\left(c_y(\xi_y \eta_{y^c}^{x,j},\eta_y)-c_y(\xi_y \eta_{y^c},\eta_y)\right)\frac{\gamma_y(\xi_y\lvert \eta_{y^c}^{x,j})}{\gamma_y(\eta_y\lvert \eta_{y^c}^{x,j})}}
       \leq 
       \frac{1}{\delta}C(1+\abs{x-y}_\infty)^{-\alpha}. 
   \end{equation}
   For the second summand on the right-hand side of \eqref{proof:variance-bound-elementary-decomposition} we can use the simple algebraic rule 
   \begin{equation}
       \frac{a}{c}-\frac{b}{d}
       =
       \frac{a-b}{c}+\frac{b(d-c)}{cd}
   \end{equation}
   and assumptions $\mathbf{(S2)},\mathbf{(R2)}$ to see that 
   \begin{equation}\label{proof:variance-bound-second-term}
       \abs{c_y(\xi_y \eta_{y^c},\eta_y)\left(\frac{\gamma_y(\xi_y\lvert \eta_{y^c}^{x,j})}{\gamma_y(\eta_y\lvert \eta_{y^c}^{x,j})}-\frac{\gamma_y(\xi_y\lvert \eta_{y^c})}{\gamma_y(\eta_y\lvert \eta_{y^c})}\right)}
       \leq
       c_* \left(\frac{1}{\delta}\delta_x \gamma_y(\xi_y\lvert \cdot)+\frac{1}{\delta^2}\delta_x \gamma_y(\eta_y\lvert \cdot)\right). 
   \end{equation}
   Adding the bounds for \eqref{proof:variance-bound-first-term} and \eqref{proof:variance-bound-second-term}, taking the supremum over $\eta\in \Omega$ and $j\in \Omega_0$,  summing over $\xi_y \in \Omega_0$ yields via assumption $\mathbf{(S3_\alpha)}$
   \begin{equation}
       \delta_x \hat{c}_y \leq C'(1+\abs{x-y}_\infty)^{-\alpha}
   \end{equation}
   for some suitable constant $C'>0$ depending on $\delta, c_*,C$. Putting this together with the bound for $\delta_x c_y$ yields the claimed bound on the covariance. 
\end{proof}
\subsection{Exact cancellations}
The exact cancellations are a consequence of the following \textit{global balance} identity (also called \textit{oscillation equations} in \cite{jahnel_dynamical_2023} but the author is not a fan of this name anymore). For binary local state spaces, the analogous identity first appeared in \cite{kunsch_non_1984} as a necessary condition for stationarity of some Gibbs measure $\mu \in \mathscr{G}(\gamma)$ with respect to the dynamics generated by $\mathscr{L}$. 
\begin{proposition}[Global balance]\label{proposition:global-balance-identity}
    Assume $\mathbf{(S1), (S2), (S3_\alpha)}$ and $\mathbf{(R1), (R2), (R3_\alpha)}$ for some
    $\alpha>d$, and that  some Gibbs measure $\mu \in \mathscr{G}(\gamma)$ is stationary for the dynamics. Then for all $z\in \Z^d$, $i\in \Omega_0$, and \emph{all} $\eta\in \Omega$
    \begin{equation}\label{eqn:global-balance}
        \sum_{x\in \Z^d}\nabla^i_z(c_x -\hat{c}_x)(\eta) = 0,
    \end{equation}
    where the series converges absolutely, uniformly in $\eta$. 
\end{proposition}

In the present setting of general finite local state spaces, this identity was first shown in \cite[Proposition 18]{jahnel_dynamical_2023}, where it is stated under the additional assumption of translation-invariance. However, translation-invariance never enters the proof and it can therefore be adapted to our possibly spatially inhomogeneous setting without too much effort. Since Proposition~\ref{proposition:global-balance-identity} is a key step for both of our main results, we provide the full proof. 

For this, we will need two more technical helpers to make our life a little easier. The first one tells us how Gibbs measures transform if the spin at a certain site is set to some fixed value. 

\begin{lemma}\label{lemma:density-calculation}
    Assume $\mathbf{(S2)}$ holds. For $x\in\Z^d$ and $\xi_x \in \Omega_0$ we define a map
    \begin{equation*}
        G^x_{\xi_x}:\Omega \to [\xi_x] = \{\omega\in \Omega\colon \omega_x = \xi_x\}, \quad \eta \mapsto \xi_x \eta_{x^c}.
    \end{equation*}
    Then, for $\mu \in \mathscr{G}(\gamma)$ and $\zeta_x \in \Omega_0$ we have that $\mu$-almost surely 
    \begin{equation}
        \frac{d((\mathbf{1}_{[\zeta_x]}\mu)\circ (G^x_{\xi_x})^{-1})}{d\mu}(\eta) = \mathbf{1}_{[\xi_x]}(\eta)\frac{\gamma_x(\zeta_x\lvert \eta_{x^c})}{\gamma_x(\xi_x\lvert \eta_{x^c})}, \quad \eta \in \Omega. 
    \end{equation}
\end{lemma}

\begin{proof}
    Let $\Lambda \Subset \Z^d$ be such that $x\in \Lambda$ and let $\chi_\Lambda \in \Omega_\Lambda$. Since $(\mathbf{1}_{[\zeta_x]}\mu) \circ (G^x_{\xi_x})^{-1}$ is concentrated on $[\xi_x]$, it suffices to consider cylinder events of the form $[\xi_x\chi_{\Lambda \setminus \{x\}}]$, for which we have
    \begin{equation}
        \begin{split}
            ((\mathbf{1}_{[\zeta_x]}\mu) \circ (G^x_{\xi_x})^{-1})([\xi_x\chi_{\Lambda \setminus \{x\}}])
            &=
            \mu([\zeta_x\chi_{\Lambda \setminus \{x\}}])
            \\
            &=\int_\Omega \mathbb{E}_\mu[\mathbf{1}_{\zeta_x}\lvert \mathcal{F}_{x^c}](\omega)\mathbf{1}_{\chi_{\Lambda \setminus \{x\}}}(\omega)\mu(d\omega). 
        \end{split}
    \end{equation}
    Since $\mu$ is a Gibbs measure for $\gamma$, we can rewrite the right-hand side as  
    \begin{equation}
        \begin{split}
            \int_\Omega \mathbb{E}_\mu[\mathbf{1}_{\zeta_x}\lvert \mathcal{F}_{x^c}](\omega)\mathbf{1}_{\chi_{\Lambda \setminus \{x\}}}(\omega)\mu(d\omega)
            &=
            \int_\Omega \gamma_x(\zeta_x\lvert \omega_{x^c})\mathbf{1}_{\chi_{\Lambda \setminus \{x\}}}(\omega)\mu(d\omega)
            \\
            &=
            \int_\Omega \frac{\gamma_x(\zeta_x\lvert \omega_{x^c})}{\gamma_x(\xi_x\lvert \omega_{x^c})}\gamma_x(\xi_x\lvert \omega_{x^c})\mathbf{1}_{\chi_{\Lambda \setminus \{x\}}}(\omega)\mu(d\omega)
            \\
            &=
            \int_\Omega \mathbb{E}_\mu\left[\frac{\gamma_x(\zeta_x\lvert \cdot_{x^c})}{\gamma_x(\xi_x\lvert \cdot_{x^c})} \mathbf{1}_{\xi_x}\mathbf{1}_{\chi_{\Lambda \setminus \{x\}}} \lvert \mathcal{F}_{x^c} \right](\omega) \mu(d\omega)
            \\
            &=
            \int_\Omega \frac{\gamma_x(\zeta_x \lvert \omega_{x^c})}{\gamma_x(\xi_x\lvert \omega_{x^c})}\mathbf{1}_{\xi_x \chi_{\Lambda \setminus \{x\}}}(\omega)\mu(d\omega).
        \end{split}
    \end{equation}
    Since cylinder events generate $\mathcal{F}$, this gives the claimed density. 
\end{proof}

The second technical helper is reminiscent of Lebesgue's differentiation theorem and has often proven to be useful, see also \cite{jahnel_long-time_2025} for a quantitative version. 

\begin{lemma}[Differentiation lemma]\label{lemma:differentiation-lemma}
    Let $\rho$ be a probability measure on $\Omega$ such that we have $\rho(\eta_\Lambda)>0$ for all $\Lambda \Subset \Z^d$ and $\eta \in \Omega$. Then, for any continuous function $f:\Omega \to \R$ we have for all $\eta \in \Omega$
    \begin{equation*}
        \lim_{\Lambda \uparrow \Z^d} \frac{1}{\rho(\eta_\Lambda)}\int \mathbf{1}_{\eta_\Lambda}(\xi)f(\xi)\rho(d\xi) = f(\eta).
    \end{equation*}
    Moreover, the convergence is uniform in $\eta\in \Omega$. 
\end{lemma}

Since we assumed that the specification $\gamma$ is non-null, we in particular get that the hypothesis of the differentiation lemma holds for every element of $\mathscr{G}(\gamma)$. 

\begin{proof}
    First note that for fixed $\Lambda \Subset \Z^d$ and $\eta \in \Omega$ we have the trivial inequalities
    \begin{equation}\label{proof:diff-lemma-trivial-bounds}
        -\infty < \inf_{\xi: \xi_\Lambda = \eta_\Lambda} f(\xi) \leq f(\eta) \leq \sup_{\xi: \xi_\Lambda = \eta_\Lambda}f(\xi) < +\infty.
    \end{equation}
    By continuity of $f$ we get 
    \begin{equation*}
        \lim_{\Lambda \uparrow \Z^d}\inf_{\xi: \xi_\Lambda = \eta_\Lambda}f(\xi) = f(\eta)
        \quad 
        \text{and}
        \quad 
        \lim_{\Lambda \uparrow \Z^d}\sup_{\xi: \xi_\Lambda = \eta_\Lambda}f(\xi) = f(\eta).
    \end{equation*}
    Combining this with \eqref{proof:diff-lemma-trivial-bounds} and the squeeze theorem (for nets) from real analysis yields 
    \begin{equation*}
        \lim_{\Lambda \uparrow \Z^d}\frac{1}{\rho(\eta_\Lambda)}\int \mathbf{1}_{\eta_\Lambda}(\xi) f(\xi) \rho(d\xi) = f(\eta), 
    \end{equation*}
    as claimed. The uniformity follows from compactness of $\Omega$. 
\end{proof}

With both of our technical helpers in place, we can now proceed to prove that the global balance identity for $\gamma$ is a necessary criterion for stationarity of some element of $\mathscr{G}(\gamma)$. 
\begin{proof}[Proof of Proposition~\ref{proposition:global-balance-identity}]
    For fixed $z \in \Z^d$ and $i \in \Omega_0$ we define functions $h_x:\Omega\to\R$ for each $x \in \Z^d$ by
    \begin{equation*}
        h_x(\eta) := \nabla^i_z(c_x-\hat{c}_x)(\eta), \quad \eta \in \Omega. 
    \end{equation*}
    We have to show that $\sum_{x\in \Z^d}h_x = 0$. To do this, we will first show that 
    \begin{equation*}
        \int \Big(\sum_{x\in\Z^d}h_x\Big)^2\mu(d\eta) = 0
    \end{equation*}
    and then use Lemma~\ref{lemma:differentiation-lemma} to conclude that the integrand vanishes everywhere (and not just $\mu$-almost everywhere for some nullset that may depend on $\mu$). To do this, we first calculate the cross terms $\mu(h_x h_y)$ for arbitrary $y \in \Z^d$. As a first step, we split the expression in two parts, namely
    \begin{equation}
    \begin{split}
        \mu(h_x h_y) 
        &=
         \int_\Omega h_x(\eta)
     (c_y-\hat{c}_y)(\eta^{z,i})\mu(d\eta)\\
  &\quad-\int_\Omega h_x(\eta) 
     (c_y-\hat{c}_y)(\eta) \mu(d\eta)
  =: \mathbf{I}+\mathbf{II}.
    \end{split}
    \end{equation}
    Using the switching Lemma, we can write the second term as 
    \begin{equation*}
        \mathbf{II} = \sum_{j\in\Omega_0}\int_\Omega c_y(\eta, j)[h_x(\eta^{y,j})-h_x(\eta)]\mu(d\eta). 
    \end{equation*}
    For the first term we decompose according to the value $k\in\Omega_0$ of the spin at $z$ and apply Lemma~\ref{lemma:density-calculation} to obtain
    \begin{align*}
        \mathbf{I}
        &= \sum_{k\in\Omega_0}\int_{[k_z]} h_x(\omega)(c_y-\hat{c}_y)(\omega^{z,i})\mu(d\omega)\\
        &= \sum_{k\in\Omega_0}\int_\Omega h_x(\omega^{z,k})(c_y-\hat{c}_y)(\omega)
           (\mathbf{1}_{[k_z]}\mu)\circ(G^z_i)^{-1}(d\omega)\\
        &= \sum_{k\in\Omega_0}\int_\Omega \mathbf{1}_{[i_z]}(\omega)h_x(\omega^{z,k})
           \frac{\gamma_z(k\mid\omega_{z^c})}{\gamma_z(i\mid\omega_{z^c})}
           (c_y-\hat{c}_y)(\omega)\mu(d\omega).
    \end{align*}
    So, if we define a function $g_x:\Omega\to\R$ by
    \begin{equation*}
        g_x(\omega) := \mathbf{1}_{[i_z]}(\omega)\sum_{k\in\Omega_0}h_x(\omega^{z,k})
        \frac{\gamma_z(k\mid\omega_{z^c})}{\gamma_z(i\mid\omega_{z^c})},
        \quad \omega\in\Omega,
    \end{equation*}
    then we can use the switching Lemma once more to write
    \begin{equation*}
        \mathbf{I} = -\sum_{j\in\Omega_0}\int_\Omega c_y(\omega, j)[g_x(\omega^{y,j})-g_x(\omega)]\mu(d\omega).
    \end{equation*}
    Combining the above calculations with the assumption that $\mu$ is stationary for the dynamics generated by $\mathscr{L}$ implies that for all $x\in\Z^d$ we have
    \begin{equation}\label{equation:generator-rewrite}
        \int_\Omega h_x(\eta)\sum_{y\in\Z^d}h_y(\eta)\mu(d\eta)
        = \int_\Omega\mathscr{L}(h_x-g_x)(\eta)\mu(d\eta) = 0.
    \end{equation}
    At this point, note that our assumptions on the rates and the specification ensure that the series $\sum_{x\in\Z^d}h_x$ converges absolutely, uniformly in $\eta\in\Omega$, and that
    \begin{equation*}
        h_x,g_x\in D(\Omega)\subset\text{dom}(\mathscr{L}),
    \end{equation*}
    so applying the generator $\mathscr{L}$ to the function $(h_x-g_x)$ is a well-defined operation.
    By summing \eqref{equation:generator-rewrite} over all $x\in\Z^d$ we obtain
    \begin{equation}\label{equation:square-vanishes}
        \int_\Omega\Big(\sum_{x\in\Z^d}h_x(\eta)\Big)^2\mu(d\eta)=0.
    \end{equation}
    This only tells us that $\sum_{x\in\Z^d}h_x=0$ holds for $\mu$-almost every $\eta\in\Omega$.
    However, since $\mu$ is non-null by $\mathbf{(S2)}$, we can use Lemma~\ref{lemma:differentiation-lemma} to conclude that it holds for every $\eta\in\Omega$.
    Indeed, fix a sequence $(\Lambda_n)_{n\in\mathbb{N}}$ of finite subvolumes such that $\Lambda_n\uparrow\Z^d$.
    By non-nullness of $\mu$ and \eqref{equation:square-vanishes} we have for all $\eta\in\Omega$ and $n\in\mathbb{N}$
    \begin{equation*}
        \frac{1}{\mu(\eta_{\Lambda_n})}\int_\Omega\mathbf{1}_{\eta_{\Lambda_n}}(\omega)
        \Big(\sum_{x\in\Z^d}h_x(\omega)\Big)^2\mu(d\omega)=0.
    \end{equation*}
    Now note that our assumptions on the specification and the rates imply that the integrand in \eqref{equation:square-vanishes} is a continuous function. This can for example be verified by using the estimates from the proof of Lemma~\ref{lemma:covariance-bounds}.
    By letting $n$ go to infinity and applying Lemma~\ref{lemma:differentiation-lemma} we see that for all $\eta\in\Omega$ we have
    \begin{equation*}
        \sum_{x\in\Z^d}h_x(\eta)=\sum_{x\in\Z^d}\nabla^i_z(c_x-\hat{c}_x)(\eta)=0.
    \end{equation*}
    This concludes the proof.
\end{proof}

With the main technical tool in place, we can now show that the error term in \eqref{eqn:expanding-square} cancels out completely. 
\begin{proof}[Proof of Lemma~\ref{lemma:exact-cancellations}]
The starting point is the identity \eqref{eqn:freezing-identity}, i.e., we can write 
\begin{equation}
    \mu\left((c_x-\hat{c}_x)(c_y-\hat{c}_y)\right)
    =
    -\mu\left((c_x-\hat{c}_x)\nabla_x^1(c_y-\hat{c}_y)\right). 
\end{equation}
Now for fixed $x$ we can use the covariance bounds from Lemma~\ref{lemma:covariance-bounds} to see that the following exchange of expectation and summation is justified and then apply the global balance identity \eqref{eqn:global-balance} to get
\begin{equation}
    \sum_{y\in \Z^d}\mu\left((c_x-\hat{c}_x)(c_y-\hat{c}_y)\right)
    =
    -
    \mu\left((c_x-\hat{c}_x)\sum_{y\in \Z^d}\nabla_x^1(c_y-\hat{c}_y)\right)
    = 
    0, 
\end{equation}
as claimed. 
\end{proof}
\subsection{Tail-orthogonality}
\begin{proof}[Proof of Lemma~\ref{lemma:tail-orthogonality}]
    By definition $\mathbb{E}_\mu[f\lvert \mathcal{T}]$ is $\mathcal{F}_{x^c}$ measurable, so we can use Lemma~\ref{lemma:conditional-switching-lemma} to see that for any $x\in \Z^d$, 
    \begin{equation*}
        \mathbb{E}_\mu[\mathbb{E}_\mu[f\lvert \mathcal{T}]w(x)(c_x-\hat{c}_x)] = 0.
    \end{equation*}
    Thus we get 
    \begin{equation*}
        \mu(\mathscr{L}f) 
        = 
        - \mu\left(f\sum_{x\in \Z^d}w(x)(c_x-\hat{c}_x)\right) 
        =
        - \mu\left((f-\mathbb{E}_\mu[f\lvert \mathcal{T}])\sum_{x\in \Z^d}w(x)(c_x-\hat{c}_x)\right),
    \end{equation*}
    as claimed.
\end{proof}
\subsection{Energy estimate}
\begin{proof}[Proof of Lemma~\ref{lemma:energy-estimate}]
    We can perform a change of variable in the summation to get
    \begin{equation}
        \mathcal{E}_J(w_R) = \frac{1}{2}\sum_{z\in\Z^d}J(z)\sum_{x\in\Z^d}(w_R(x+z)-w_R(x))^2.
    \end{equation}
    Now we can first estimate each summand for fixed $z$ and then sum over the estimates. For this, first note that the term $(w_R(x+z)-w_R(x))^2$ vanishes unless either $x$ or $x+z$ is contained in $B_{4R-1}$, so there are at most $2\abs{B_{4R-1}}\leq 2 \cdot 8^d R^d$ contributing terms. By definition of $w_R$ each of them contributes at most $\abs{z}_\infty^2/(4R^2)$, so we get 
    \begin{equation}
        \mathcal{E}_J(w_R)
        \leq 
       \frac{1}{2}\cdot 8^d R^{d-2} \sum_{z\in \Z^d}J(z)\abs{z}_\infty^2 
       \leq C' R^{d-2}
    \end{equation}
    for some constant $C'>0$. 
\end{proof}
\subsection{Error estimate}
\begin{proof}[Proof of Lemma~\ref{lemma:error-estimate}]
    For $x \in B_R$ and $i\in \Omega_0$ we can first use the definition of $g$ and then subtract the identity \eqref{eqn:global-balance} to get 
    \begin{equation}
        \nabla^i_xg(\eta) 
        = 
        \sum_{z\in\Z^d}w(z)\nabla^i_x(c_z-\hat{c}_z)(\eta)
        =
        \sum_{z\in \Z^d}(w(z)-1)\nabla^i_x(c_z-\hat{c}_z)(\eta).
    \end{equation}
    By definition of $w$, the coefficient $(w(z)-1)$ vanishes for all $z\in B_{2R}$ and takes values in $[-1,0]$ otherwise. For $z\notin B_{2R}$ and $x\in B_R$ we have $\abs{x-z}_\infty\geq R+1$, so by taking the supremum over $\eta$ and $i$ we get  
    \begin{equation}
        \delta_x g \leq \sum_{z\notin B_{2R}}\delta_x (c_z-\hat{c}_z) \leq C'\sum_{\abs{y}_\infty> R}(1+\abs{y}_\infty)^{-\alpha}, \quad x\in B_R
    \end{equation}
    for some suitable constant $C'>0$. 
    Summing this over $x\in B_R$ yields 
    \begin{equation}
        \sum_{x\in B_R} \delta_x g \leq C'\abs{B_R}\sum_{\abs{y}_\infty>R}(1+\abs{y}_\infty)^{-\alpha},
    \end{equation}
    as claimed. 
\end{proof}

\subsection*{Use of artificial intelligence}
AI was only used in the very last stage for fixing some typos. The writing, ideas and proofs are entirely due to the author.

\subsection*{Acknowledgements}
The author thanks Marek Biskup, from whom he learnt most of what he does about Mermin--Wagner-type theorems and their proofs. The author gratefully acknowledges financial support from the German Academic Exchange Service (DAAD) during a research stay from January until June 2025 at University of California, Los Angeles, where this project was started, the Leibniz Gemeinschaft within Benedikt Jahnel's Leibniz Junior
Research Group on \textit{Probabilistic Methods for Dynamic Communication Networks} as part of the Leibniz Competition, and the Deutsche Forschungsgemeinschaft (DFG, German Research Foundation) under Germany’s Excellence Strategy EXC 2044/2 –390685587, \textit{Mathematics Münster: Dynamics–Geometry–Structure} during the final stages of writing up this manuscript.

\renewcommand*{\bibfont}{\footnotesize}
\printbibliography 
\end{document}